\documentclass[a4paper]{amsart}
\usepackage{a4wide}
\usepackage{mathtools,esint}
\usepackage[colorlinks=true,linkcolor=blue,citecolor=blue,urlcolor=blue]{hyperref}
\usepackage{amsmath}
\usepackage{amssymb}
\usepackage{amsthm}
\usepackage{graphicx}
\usepackage{float}
\usepackage{pgfplots}
\pgfplotsset{compat=1.18}
\usepackage{tikz}
\usetikzlibrary{arrows.meta}
\usepackage{subcaption}
\usepackage{multirow}

\theoremstyle{plain}%
\newtheorem{theorem}{Theorem}[section]%
\newtheorem{lemma}{Lemma}[section]%

\theoremstyle{remark}%
\newtheorem{remark}{Remark}[section]%

\theoremstyle{definition}%

\theoremstyle{plain}%
\newtheorem{corollary}{Corollary}[section]%

\numberwithin{equation}{section}

\DeclareMathOperator{\Ric}{Ric}

\newcommand{\Vneg}{{\operatorname{Ric}_0^-}}
\newcommand{\avint}{\mathop{\fint}}

\begin{document}
	
	\title[Hamilton-type gradient estimates via Moser iteration]{Local Hamilton-type gradient estimates for the heat equation on collapsing manifolds via parabolic Moser iteration}

%    author one information

\author[Y.-J. Miao]{Yijie Miao}
\address{School of Mathematics, Southeast University, Nanjing 211189, P. R. China}
\email{yijiemiao@seu.edu.cn}

\author[B. Shen]{Bin Shen}
\address{School of Mathematics, Southeast University, Nanjing 211189, P. R. China}
\email{shenbin@seu.edu.cn}

\author[Y.-H. Zhu]{Yuhan Zhu}
\address{Department of Mathematics, Lehigh University, Bethlehem, 18015, PA, U.S.A.}
\email{yuz725@lehigh.edu}

%    \subjclass is required.

%    Abstract is required.
\begin{abstract}
We study local gradient estimates for positive solutions of the heat equation on complete Riemannian manifolds under a small normalized integral Ricci curvature bound, a setting that allows volume collapse. 
We derive a local elliptic-type gradient estimate by parabolic Moser iteration when the normalized integral Ricci curvature is sufficiently small. 
This result demonstrates how parabolic Moser iteration can be applied on collapsing manifolds to obtain gradient estimates for parabolic equations.
\end{abstract}
\maketitle

\section{Introduction}
Let $(M^n,g)$ be a complete Riemannian manifold. We consider positive solutions to the heat equation 
\begin{equation}\label{eq:heat-main}
	u_t=\Delta_g u.
\end{equation}
Gradient estimates for these solutions are closely related to Harnack inequalities and heat kernel bounds. 
P.~Li and S.-T.~Yau \cite{LY:1986} proved that, when the Ricci curvature is nonnegative, a positive heat solution satisfies
\begin{equation*}
	\frac{|\nabla u|^2}{u^2}-\frac{u_t}{u}\leq\frac{n}{2t}.
\end{equation*}
For bounded positive solutions on closed manifolds, R.~S.~Hamilton \cite{Hamilton:1993} obtained a spatial gradient estimate. 
If $\Ric\ge -Kg$, $K\ge 0$, and $0<u\leq A$, then
\begin{equation}\label{eq:hamilton-background}
	t\frac{|\nabla u|^2}{u^2}\leq(1+2Kt)\log\frac Au.
\end{equation}
B.~L.~Kotschwar \cite{Kotschwar:2007} extended this estimate to complete noncompact manifolds for globally bounded positive solutions. 
Local spatial estimates were developed by P.~Souplet and Q.~S.~Zhang \cite{SoupletZhang:2006}, which are commonly called Souplet--Zhang-type gradient estimates for the heat equation. 
More recently, L.~D.~Chabi and P.~Souplet \cite[Theorem~2]{ChabiSouplet:2026} obtained a refined local estimate under the pointwise lower bound $\Ric\ge -Kg$. In the range $\ell=\log(A/u)>1/2$, their estimate has the form
\begin{equation*}
	\frac{|\nabla u|^2}{u^2}
	\leq C(n)\left[\frac{\ell^2}{R^2}
	+\left(\frac1t+K\right)\ell\right]
\end{equation*}
on a smaller spatial ball. All these results, however, assume a pointwise lower bound on the Ricci curvature. 
It is natural to ask what remains true when such a pointwise bound is unavailable.

%A pointwise lower bound on $\Ric$ excludes a large class of geometrically meaningful manifolds, including those that collapse in volume, those whose negative part of Ricci curvature is only small in an integral sense, and Gromov--Hausdorff limits of such spaces.
A uniform pointwise lower bound on $\Ric$ can be too restrictive when negative curvature is large on small sets but remains small in an integral sense.
We study gradient estimates under an integral curvature condition, without assuming volume noncollapse.
The integral curvature condition
\begin{equation}\label{eq:k-int}
	k(p,R_0)=\sup_{x\in M}R_0^2\left(\avint_{B_{R_0}(x)}\Vneg^p d\mu\right)^{1/p}\leq\kappa, \qquad p>n/2,
\end{equation}
where $\Vneg=\max\{0,-\rho\}$ is the negative part of the least eigenvalue $\rho$ of $\Ric_g$, is designed to cover these settings (see \cite{Lu:2024,PetersenWei:1997,WangWang:2024,Wang:2022,Wang:2025,ZZ:2017} and the references therein).
Replacing a pointwise bound by \eqref{eq:k-int}, however, creates three substantial difficulties.
First, the Bochner term $-2\Ric(\nabla f,\nabla f)$ can no longer be absorbed pointwise by $2K|\nabla f|^2$, since \eqref{eq:k-int} controls $\Vneg$ only in an integral sense. 
Second, volume collapse makes the constants in Sobolev inequalities and heat kernel bounds degenerate, so the classical Moser iteration, which relies on a noncollapsing Sobolev inequality, is not directly applicable. 
The local Sobolev inequalities of X.~Dai, G.~Wei and Z.~Zhang \cite{DWZ:2018}, which require no volume noncollapsing hypothesis, provide a suitable analytic framework. 
Third, the maximum principle cannot absorb a curvature term that is known only in $L^p$, and one has to resort to energy and iteration methods instead.

On collapsing manifolds, the main approach developed for gradient estimates of parabolic equations is based on the maximum principle and heat kernel estimates.
Q.-S. Zhang and M. Zhu introduced an auxiliary parabolic function $J$ related to the heat kernel to obtain a general type of Li-Yau estimates of the heat equation \cite{ZZ:2017}, and later this method had been applied to heat-type equations with various source terms \cite{Wang:2022,Wang:2025}. 

For elliptic equations, by contrast, Nash--Moser iteration has been successfully developed to derive local gradient estimates under pointwise Ricci lower bounds (see, for instance, \cite{HWW2024, WZ2026}) as well as under integral Ricci curvature conditions \cite{WangWang:2024}. 
Its appeal is structural, since it requires only weak regularity of the solution and absorbs an $L^p$ curvature term into a gradient term plus a lower-order term through energy inequalities, which matches the exact form of \eqref{eq:k-int}. 
For parabolic equations, Moser iteration has also been successfully applied to porous medium and fast diffusion equations under pointwise Ricci lower bounds \cite{HS2025}. However, a parabolic Moser iteration on collapsing manifolds under integral Ricci curvature bounds has not yet been developed.

This is the gap that the present paper addresses. We develop a parabolic Moser argument for a power-weighted gradient and keep the constants uniform in the weight parameter. 
The advantages of this approach are fourfold. The curvature term is handled by energy: H\"older's inequality, spatial interpolation and a weighted Young inequality absorb the $L^p$ curvature term into $\frac14\int|\nabla w|^2$ plus a lower-order term, so that no pointwise control of $\Ric$ is needed.
The argument does not use heat-kernel estimates or an auxiliary parabolic function $J$.
%The argument does not rely on heat kernel estimates, and thus avoids the circular dependence inherent in the heat kernel route. 
It requires only that $u$ be a smooth positive solution, which is the natural regularity for the energy identities. Finally, the weight $\omega=(u/A)^\alpha$ is chosen so that the iteration constants are independent of $\alpha$, and this uniformity is what allows us to take $\alpha=\min\{1/2,1/L(x,t)\}$ at the end and convert the parameter estimate into the logarithmic form below. 
In contrast with non-weighted elliptic iterations under integral curvature bounds \cite{WangWang:2024} and parabolic iterations under pointwise curvature bounds \cite{HS2025}, the power weight and the uniformity of all constants in $\alpha$ are the key new ingredients here.

To state the result, let $\rho(x)$ denote the least eigenvalue of $\Ric_g(x)$, and define $\Vneg(x)=\max\{0,-\rho(x)\}$. For $p>n/2$ define
\begin{equation}\label{eq:k-intro}
	k(x,p,r)=r^2\left(\avint_{B_r(x)}\Vneg^p d\mu\right)^{1/p},
	\qquad k(p,r)=\sup_{x\in M}k(x,p,r),
\end{equation}
where $B_r(x)$ is a geodesic ball and $\mu$ is Riemannian volume. Our main estimate reads
\begin{equation}\label{eq:intro-main}
	\frac{|\nabla u(x,t)|^2}{u(x,t)^2}
	\leq C\left[\frac{L(x,t)}t+\frac{L(x,t)^2}{R^2}
	+\frac{k(p,R_0)^\sigma}{R_0^2}L(x,t)^\sigma\right],
	\qquad \sigma=\frac{2p}{2p-n},
\end{equation}
with $L(x,t)=1+\log(A_t/u(x,t))$. 

When $k(p,R_0)=0$, estimate \eqref{eq:intro-main} gives $|\nabla\log u|^2\le C(L/t+L^2/R^2)$, where $A_t$ is the local maximum in \eqref{eq:A-L}. For large $\log(A_t/u)$, the time term has the same logarithmic power as Hamilton's estimate. The spatial localization contributes a term quadratic in $L$.
%It reduces to the Hamilton-type bound \eqref{eq:hamilton-background} when the integral curvature term is small. 
%The exponent $p>n/2$ is exactly the range in which the spatial interpolation between the exponents $2$ and $2n/(n-2)$ is available, and $\sigma=1/(1-n/(2p))$ is the exponent produced by this interpolation. 
At $p=n/2$, the exponent $2p/(p-1)$ arising from H\"older's inequality equals the critical Sobolev exponent $2n/(n-2)$. The strict inequality $p>n/2$ gives $\theta=n/(2p)<1$, so Young's inequality yields the absorption in \eqref{equ:Ric-absorbed} with $\sigma=(1-\theta)^{-1}$.
The restriction $n\ge 3$ is used for the critical Sobolev exponent throughout. Our main result is the following.
\begin{theorem}\label{thm:main}
	Let $(M^n,g)$ be a connected, complete Riemannian manifold without boundary, with $n\ge 3$, and let $n/2<p<\infty$. There are constants $\kappa=\kappa(n,p)>0$ and $C=C(n,p)$ with the following property. Suppose $k(p,R_0)\leq\kappa$ for some $R_0>0$. Let $0<R\leq R_0/2$, $T>0$, and let $u$ be any smooth positive solution to \eqref{eq:heat-main} on $B_{2R}(x_0)\times(0,T]$.
	For $0<t\leq T$ set
	\begin{equation}\label{eq:A-L}
		A_t=\max_{\overline B_{3R/2}(x_0)\times[t/2,t]}u,
		\qquad L(x,t)=1+\log\frac{A_t}{u(x,t)},
		\qquad \sigma=\frac{2p}{2p-n}.
	\end{equation}
	Then, for every $0<\alpha\leq1/2$ and $(x,t)\in B_R(x_0)\times(0,T]$,
	\begin{equation*}
		\left(\frac{u(x,t)}{A_t}\right)^\alpha \frac{|\nabla u(x,t)|^2}{u(x,t)^2}
		\leq C\left[\frac{1}{\alpha t} +\frac{1}{\alpha^2R^2} +\frac{k(p,R_0)^\sigma}{\alpha^\sigma R_0^2}\right],
	\end{equation*}
	where $C=C(n,p)$ is independent of $\alpha$. Consequently,
	\begin{equation}\label{eq:main}
		\frac{|\nabla u(x,t)|^2}{u(x,t)^2}
		\leq C\left[\frac{L(x,t)}t+\frac{L(x,t)^2}{R^2} +\frac{k(p,R_0)^\sigma}{R_0^2}L(x,t)^\sigma\right].
	\end{equation}
In particular, if $p\ge  n$, then
	\begin{equation}\label{eq:main-quadratic}
		\frac{|\nabla u(x,t)|}{u(x,t)}
		\leq C\left(\frac{L(x,t)}R+\sqrt{\frac{L(x,t)}t}\right).
	\end{equation}
\end{theorem}

\begin{corollary}[Global gradient estimate]\label{cor:global-heat}
Let $(M^n,g)$, $p$, and $R_0$ satisfy the geometric hypotheses of
Theorem~\ref{thm:main}. Set
\begin{equation*}
  K_{p,R_0}=\frac{k(p,R_0)}{R_0^2},\qquad\gamma=\max\left\{2,\frac{2p}{2p-n}\right\}.
\end{equation*}
Let $u$ be a smooth positive solution of the heat equation on $M\times(0,T]$. 
For each $t\in(0,T]$ for which $U_t=\sup_{M\times[t/2,t]}u<\infty$, put $\ell(x,t)=\log(U_t/u(x,t))$. 
Then, for all $x\in M$,
\begin{equation}\label{eq:global-heat}
  |\nabla\log u(x,t)|^2
  \leq C(n,p)\left[\frac{\ell(x,t)}{t}+K_{p,R_0}  \ell(x,t)\bigl(1+\ell(x,t)\bigr)^{\gamma-1}\right].
\end{equation}
In particular, $\gamma=2$ when $p\ge  n$. 
If $\Ric\ge 0$, taking $p=n$ gives the estimate
\begin{equation*}
  t|\nabla\log u(x,t)|^2\leq C(n)\log\frac{U_t}{u(x,t)}.
\end{equation*}
\end{corollary}

\begin{remark}[Keeping the weight parameter]\label{rem:fixed-alpha}
	For each fixed $\alpha_0\in(0,1/2]$, the parameter estimate gives
	\begin{equation*}
		\frac{|\nabla u(x,t)|}{u(x,t)}\leq C(n,p,\alpha_0)\left(\frac{A_t}{u(x,t)}\right)^{\alpha_0/2}\left(\frac1R+\frac1{\sqrt t}\right).
	\end{equation*}
	Here the curvature term is absorbed using $k(p,R_0)\leq\kappa\leq1$ and $R\leq R_0/2$, so this fixed-parameter estimate holds for every $p>n/2$. 
	The choice of $\alpha$ in terms of $L(x,t)$ is used to obtain the logarithmic form \eqref{eq:main}.
\end{remark}

\begin{remark}[Comparison with related estimates]\label{rem:comparison}
For $p\ge  n$, estimate \eqref{eq:main-quadratic} has spatial term $L/R$ and temporal term $\sqrt{L/t}$.
When $L$ is large, these have the same logarithmic powers as the corresponding terms in \cite[Theorem~2]{ChabiSouplet:2026}.
Their estimate assumes $\Ric\ge -Kg$ and holds for any $R>0$, with $K$ appearing explicitly in the bound.
Our estimate assumes $k(p,R_0)\leq\kappa(n,p)$ and $R\leq R_0/2$.
Under these assumptions, the curvature term in \eqref{eq:main} can be absorbed into the spatial term when $p\ge  n$.

On $\mathbb{R}^n$ ($n\ge 3$), consider the positive heat solution
\begin{equation*}
u(x,t)=(1+t)^{-n/2}\exp\left(-\frac{|x|^2}{4(1+t)}\right), \qquad t\ge 0,
\end{equation*}
which satisfies $0<u\le 1$ and $k(p,1)=0$. This example illustrates that the logarithmic factor $\log(U_t/u)$ in \eqref{eq:global-heat} cannot be omitted even on Euclidean space. Indeed, at $t=1$ and any center $x_0\in\mathbb{R}^n$, we have $|\nabla\log u(x_0,1)|^2=|x_0|^2/16$ and $U_1=\sup_{\mathbb{R}^n\times[1/2,1]} u=(3/2)^{-n/2}$, so
\begin{equation*}
\frac{1}{2}\log\frac{U_1}{u(x_0,1)}=\frac{|x_0|^2}{16}+\frac{n}{4}\log\frac{4}{3}>|\nabla\log u(x_0,1)|^2,	
\end{equation*}
consistent with \eqref{eq:global-heat}. 
By contrast, as stated in \cite[Theorem~1.1, equation~(1.4)]{Wang:2025} (which bounds $|\nabla\log u|^2$ on $B_\delta(x_0)$ without a logarithmic factor in $1/u$ by a constant $B_n$ depending only on $n$ and $\delta$), applying it at $t=1$ with $\delta=1/2$ to every ball $B_{1/2}(x_0)$ would yield $|\nabla\log u(x_0,1)|^2=|x_0|^2/16\le B_n$ for all $x_0\in\mathbb{R}^n$, which fails as $|x_0|\to\infty$.

The emphasis here is the direct Moser iteration proof, with constants uniform in the weight parameter and the curvature contribution displayed explicitly.
    %  In the pointwise case $\Ric\ge -Kg$, the estimate \eqref{eq:main} recovers the Chabi--Souplet bound up to the constant $C(n,p)$, with $K$ playing the role of the integral curvature term. Compared with W.~Wang \cite[Corollary~1.4]{Wang:2022}, the temporal factor here is $L/t$ rather than $\sqrt{L/t}$. This difference is a consequence of the direct parabolic Moser iteration, in which the time derivative enters the energy identity at the same order as the gradient term, rather than through an auxiliary function $J$ and a localized maximum principle. The emphasis here is the direct Moser iteration proof, with constants uniform in the weight parameter and the curvature contribution displayed explicitly.
\end{remark}

The paper is organized as follows. Section~\ref{sec:prelim} collects the geometric inequalities and cutoff functions used in the proof. In Section~\ref{sec3}, we establish the weighted energy and integral estimates, carry out the parabolic Moser iteration, and prove Theorem~\ref{thm:main} and Corollary~\ref{cor:global-heat}.

\section{Preliminaries}\label{sec:prelim}
In this section, we collect the inequalities and construct the cutoff functions needed in the proof.

We use $\Delta=\operatorname{div}\nabla$, so that the forward heat equation is $u_t=\Delta u$. All gradients, Hessians and norms are taken with respect to the fixed metric $g$ unless another metric is specified. Define $V(x,r)=\mu(B_r(x))$. The negative part $\Vneg=\max\{0,-\rho(x)\}$ is a scalar function, and $\Ric(X,X)\ge -\Vneg|X|^2$ for every tangent vector $X\in T_xM$.
More generally one could define $\Ric_K^-(x)=\max\{0,-(n-1)K-\rho(x)\}$ for $K\ge 0$, but only $K=0$ is used here.

We use the volume comparison and Sobolev inequality in \cite{DWZ:2018}. 
For the Sobolev inequality, we include the reduction that covers compact balls as well as noncompact manifolds. Neither input requires a volume noncollapsing hypothesis.

\begin{theorem}[\cite{DWZ:2018}]\label{Vol}
For $p>n/2$ there is $\kappa_v(n,p)>0$ such that, if $k(x,p,R_0)\leq\kappa_v$, then for $0<r\leq R_0$,
\begin{equation}\label{equ2.1}
 \frac{V(x,r)}{V(x,R_0)}\ge \frac12\left(\frac r{R_0}\right)^n.
\end{equation}
Consequently,
\begin{equation}\label{eq:curvature-scale}
 k(x,p,r)\leq2^{1/p}\left(\frac r{R_0}\right)^{2-n/p}k(x,p,R_0).
\end{equation}
\end{theorem}

These are equations (2.5)--(2.6) of \cite{DWZ:2018}, with the curvature normalization \eqref{eq:k-intro}. 
The second estimate also follows directly from the first by enlarging the integral of the nonnegative function $\Vneg^p$.
\begin{lemma}[Large-scale curvature comparison]\label{lem:2.1}
Let $(M^n,g)$ be a connected, complete Riemannian manifold without boundary, and let $p>n/2$. If $k(p,R_0)\le \kappa_v(n,p)$ (the threshold in Theorem~\ref{Vol}), then for every $S\ge R_0$,
\begin{equation}\label{eq:large-scale}
k(p,S)\le c_0\left(\frac{S}{R_0}\right)^2 k(p,R_0),
\qquad c_0=(2\cdot 3^n)^{1/p}.
\end{equation}
\end{lemma}

\begin{proof}
Fix $x\in M$ and $S\ge R_0$. Since $S-R_0/3\ge 2R_0/3>0$, the closed ball $\overline{B}_{S-R_0/3}(x)$ is nonempty and compact. 
Let $\{z_i\}_{i=1}^N\subset \overline{B}_{S-R_0/3}(x)$ be a maximal $(2R_0/3)$-separated subset, which is finite by compactness. 
Then the open balls $\{B_{R_0/3}(z_i)\}_{i=1}^N$ are pairwise disjoint and contained in $B_S(x)$. 
Moreover, for any $y\in B_S(x)$, set $y'=y$ if $d(x,y)\le S-R_0/3$, otherwise let $y'$ be the point at distance $S-R_0/3$ from $x$ along a minimizing geodesic from $x$ to $y$, so that $d(y,y')=d(x,y)-(S-R_0/3)<R_0/3$. 
In both cases $y'\in \overline{B}_{S-R_0/3}(x)$, so maximality gives an index $i$ with $d(y',z_i)<2R_0/3$, and hence $d(y,z_i)\le d(y,y')+d(y',z_i)<R_0$. Thus $B_S(x)\subset \bigcup_{i=1}^N B_{R_0}(z_i)$.

Using the definition of $k(p,R_0)$, Theorem~\ref{Vol} at radius $r=R_0/3$, and the disjointness of $\{B_{R_0/3}(z_i)\}_{i=1}^N\subset B_S(x)$, we obtain
\begin{align*}
\int_{B_S(x)} (\mathrm{Ric}_0^-)^p d\mu
&\le \sum_{i=1}^N \int_{B_{R_0}(z_i)} (\mathrm{Ric}_0^-)^p d\mu
 \le \frac{k(p,R_0)^p}{R_0^{2p}}\sum_{i=1}^N V(z_i,R_0) \\
&\le 2\cdot 3^n \frac{k(p,R_0)^p}{R_0^{2p}}\sum_{i=1}^N V(z_i,R_0/3)
 \le 2\cdot 3^n \frac{k(p,R_0)^p}{R_0^{2p}} V(x,S).
\end{align*}
Dividing by $V(x,S)$, taking the $1/p$-th power, multiplying by $S^2$, and taking the supremum over $x\in M$ yields \eqref{eq:large-scale}.
\end{proof}
The following form of the Sobolev inequality follows from the local Dirichlet estimate of X.~Dai, G.~Wei and Z.~Zhang and the global Neumann estimate recalled in the same paper. 
The zero-order term includes balls that fill a compact manifold.

\begin{theorem}[Local Sobolev inequality]\label{Sob-ineq}
Let $n\ge 3$ and $p>n/2$. There is $\kappa_s(n,p)>0$ such that, on any connected complete manifold without boundary, $k(p,R_0)\leq\kappa_s$ implies
\begin{equation}\label{Sob}
 \left(\int_{B_r(x)}|v|^{2m} d\mu\right)^{1/m}
 \leq C_S(n,p)V(x,r)^{-2/n} \left[r^2\int_{B_r(x)}|\nabla v|^2 d\mu+\int_{B_r(x)}v^2 d\mu\right]
\end{equation}
for $0<r\leq R_0$ and $v\in C_c^\infty(B_r(x))$, where $m=n/(n-2)$.
\end{theorem}
\begin{proof}
If $M$ is noncompact, or compact with diameter $D>4r$, then $\partial B_{2r}(x)\ne\varnothing$. 
%After scaling by $2r$, \cite[Theorem~1.1 and Corollary~4.6]{DWZ:2018} gives \eqref{Sob} without the zero-order term. 
After scaling by $2r$, \cite[Theorem~1.1 and Corollary~4.6]{DWZ:2018} yields the local $W^{1,1}$ Sobolev inequality
\begin{equation*}
\left(\frac{1}{V(x,r)}\int_{B_r(x)} |f|^{\frac{n}{n-1}} d\mu\right)^{\frac{n-1}{n}}
\le C(n,p) \frac{r}{V(x,r)}\int_{B_r(x)} |\nabla f| d\mu
\end{equation*}
for every $f\in C_c^\infty(B_r(x))$. 
Applying this to $f=|v|^{\frac{2(n-1)}{n-2}}$ (via standard approximation at $v=0$) and using H\"older's inequality on the right-hand side,
\begin{equation*}
\int_{B_r(x)} |\nabla f| d\mu
\le \frac{2(n-1)}{n-2}\left(\int_{B_r(x)} |v|^{2m}  d\mu\right)^{1/2} \left(\int_{B_r(x)} |\nabla v|^2  d\mu\right)^{1/2},
\end{equation*}
we divide by $(\int_{B_r(x)} |v|^{2m} d\mu)^{1/2}$ and square both sides to obtain \eqref{Sob} without the zero-order term.
Upon requiring $\kappa_s(n,p)\le \kappa_v(n,p)$ and decreasing $\kappa_s(n,p)$ if necessary, the required smallness at scale $2r\le 2R_0$ follows from \eqref{eq:curvature-scale} (when $2r\le R_0$) and Lemma~\ref{lem:2.1} (when $R_0<2r\le 2R_0$).

In the remaining case $M$ is compact and $D\leq 4r\leq 4R_0$. Since $B_{2D}(x)=M$ and $2D\leq8R_0$, the same scale comparisons give $D^2(\avint_M\Vneg^p d\mu)^{1/p}=k(p,2D)/4\leq C(n,p)\kappa_s$. The standard $W^{1,2}$ consequence of the global Neumann estimate \cite[Theorems~2.7 and~2.9]{DWZ:2018}, rescaled to diameter $D$, gives
\begin{equation}\label{eq:global-sobolev}
 \left(\int_M |v|^{2n/(n-2)} d\mu\right)^{(n-2)/n}
 \leq C(n,p)\mu(M)^{-2/n}
       \left[D^2\int_M|\nabla v|^2 d\mu+\int_M v^2 d\mu\right].
\end{equation}
Applying this to the zero extension of $v$, and using $D\leq4r$ and $\mu(M)\ge  V(x,r)$, proves \eqref{Sob}.
\end{proof}

The zero-order term permits balls that cover an entire compact manifold. 
It will be retained in the iteration, so no noncompactness or proper-ball assumption is needed in Theorem~\ref{thm:main}. 
The dimensional restriction $n\ge 3$ is used in the critical exponent throughout.

\medskip
\noindent We next choose the cutoff functions.\label{sec:cutoffs}
Only first derivatives of spatial cutoffs will be used. 
%For $0<r<r'$ the distance function gives a compactly supported Lipschitz cutoff equal to one on $B_r$ and zero outside $B_{r'}$, with $|\nabla\eta|\leq C/(r'-r)$ almost everywhere. 
For $0<r<r'$, let $r'':=(r+r')/2$ and define
\begin{equation*}
\eta(x):=\max\left\{0,\min\left\{1,\frac{r''-d(o,x)}{r''-r}\right\}\right\}.
\end{equation*}
Then $\eta\in\mathrm{Lip}_c(B_{r'})$ satisfies $0\le\eta\le 1$, $\eta=1$ on $B_r$, $\operatorname{supp}(\eta)\subset\overline{B}_{r''}\subset B_{r'}$, and $|\nabla\eta|\le 2/(r'-r)$ almost everywhere.
The integral formulas below extend to such cutoffs by $W^{1,2}$ approximation, since the smooth solution and its derivatives are bounded on the compact supports in question.

For $0<\tau<\tau'$ a smooth time cutoff $\lambda$ can be chosen to vanish for $t\leq s-\tau'R^2$ and to equal one for $s-\tau R^2\leq t\leq s$, with
\begin{equation}\label{eq:time-cutoff}
 0\leq\lambda\leq1,\qquad
 |\lambda'(t)|\leq\frac{C}{(\tau'-\tau)R^2}\quad(t\leq s).
\end{equation}
If desired, extend it with compact support in $(s-\tau'R^2,s+\delta)$ for any $\delta>0$. 
We integrate the energy inequality up to an arbitrary terminal time $l \leq s$, retaining the terminal energy term.

\section{Gradient estimates for integral Ricci curvature}\label{sec3}
In this section, we obtain the local gradient estimate by Moser's iteration. 
The argument combines spatial absorption of the curvature term with parabolic iteration. We begin on the spatially normalized cylinder
\begin{equation*}
 Q_\alpha=B_2(o)\times(-\alpha,0],\qquad 0<\alpha\leq\frac12,
\end{equation*}
and restore the spatial and temporal scales at the end of the proof.
Define $V=\mu(B_2(o))$. Until stated otherwise, the integrals below are with respect to the unnormalized Riemannian measure $d\mu$.
The normalized local Sobolev inequality gives
\begin{equation}\label{eq:unit-sobolev}
 \left(\int_{B_2}|v|^{2m} d\mu\right)^{1/m}
 \leq S V^{-2/n}\int_{B_2}(|\nabla v|^2+v^2) d\mu,
 \qquad m=\frac{n}{n-2},
\end{equation}
for spatially compactly supported $v$, where $S$ is independent of $V$ and $\alpha$. 
The zero-order term allows the ball to cover a compact manifold.

Let $u$ be a positive solution of
\begin{equation}
 u_t=\Delta u
\end{equation}
on this cylinder, and suppose $u\leq A$ there, with $A$ fixed.
Denote
\begin{equation*}
 f=\log u,\qquad H=|\nabla f|^2,
 \qquad \mathcal V=\operatorname{Ric}_0^-.
\end{equation*}
Since $u_t=\Delta u$,
\begin{equation}
 f_t-\Delta f
 =\frac{u_t}{u}-\left(\frac{\Delta u}{u}-\frac{|\nabla u|^2}{u^2}\right)=H.
\end{equation}
By Bochner's formula,
\begin{align}
 (\Delta-\partial_t)H
 &=2\operatorname{Ric}(\nabla f,\nabla f)+2|\nabla^2f|^2+2\langle\nabla f,\nabla\Delta f\rangle-2\langle\nabla f,\nabla f_t\rangle\notag\\
 &=2\operatorname{Ric}(\nabla f,\nabla f)+2|\nabla^2f|^2-2\langle\nabla f,\nabla H\rangle\notag\\
 &\ge -2\mathcal V H+2|\nabla^2f|^2-2\langle\nabla f,\nabla H\rangle.\label{equ:weighted-Bochner}
\end{align}
Here the trace inequality is
$|\nabla^2f|^2\ge (\Delta f)^2/n=(f_t-H)^2/n$.
To obtain a coercive term without a condition on $f_t$, set
\begin{equation*}
 \omega=(u/A)^\alpha,\qquad F=F_\alpha=\omega H.
\end{equation*}
Our aim is to bound $F_\alpha$ with explicit dependence on $\alpha$ and with all remaining constants uniform for $0<\alpha\leq1/2$. This will allow us to choose $\alpha$ in terms of $1+\log(A/u)$ after the iteration.
Since $0<u\leq A$, we have $0<\omega\leq1$ and $0\leq F\leq H$. 
Since $\omega = e^{\alpha(f-\log A)}$, direct differentiation gives
\begin{align*}
 \partial_t\omega&=\alpha\omega f_t,&
 \nabla\omega&=\alpha\omega\nabla f,&
 \Delta\omega&=\alpha\omega\Delta f+\alpha^2\omega H.
\end{align*}
Thus, for $\mathcal L=\partial_t-\Delta$,
\begin{align*}
 \mathcal L\omega
 &=\alpha\omega(f_t-\Delta f)-\alpha^2\omega H=\alpha(1-\alpha)\omega H,\\
 \nabla F&=\omega\nabla H+\alpha F\nabla f,\\
 \mathcal L(\omega H)
 &=\omega\mathcal LH+H\mathcal L\omega-2\langle\nabla\omega,\nabla H\rangle,\\
 \omega\langle\nabla f,\nabla H\rangle
 &=\langle\nabla f,\nabla F\rangle-\alpha HF.
\end{align*}
Combining these identities with \eqref{equ:weighted-Bochner},
\begin{align}
 \mathcal LF
 &=-2\omega|\nabla^2f|^2-2\omega\operatorname{Ric}(\nabla f,\nabla f)+2(1-\alpha)\omega\langle\nabla f,\nabla H\rangle+\alpha(1-\alpha)HF\notag\\
 &=-2\omega|\nabla^2f|^2-2\omega\operatorname{Ric}(\nabla f,\nabla f)+2(1-\alpha)\langle\nabla f,\nabla F\rangle-\alpha(1-\alpha)HF\notag\\
 &\leq2(1-\alpha)\langle\nabla f,\nabla F\rangle+2\mathcal V F-\alpha(1-\alpha)HF. \label{equ:F-differential}
\end{align}
The calculation above holds for $0<\alpha<1$. We restrict to $0<\alpha\leq1/2$ so that $1-\alpha\ge 1/2$ uniformly. This range also includes the choice $\alpha=\min\{1/2,L(x,t)^{-1}\}$ used at the end of the proof. 
The factor $H$ in the last term of \eqref{equ:F-differential} allows us to control the first term on its right-hand side after multiplication and integration.

Choose $\psi=\lambda\eta^2F^b$, where $\eta$ is a spatially compactly supported cutoff in $B_2$, $\lambda$ is a time cutoff, and $0\leq\lambda,\eta\leq1$. Assume
\begin{equation}\label{equ:b-condition}
 b\ge \frac{8(1-\alpha)}{\alpha}.
\end{equation}
In particular, $b>1$. The spatial derivative of the test function is
\begin{equation*}
 \nabla\psi=b\lambda\eta^2F^{b-1}\nabla F+2\lambda\eta F^b\nabla\eta.
\end{equation*}
Multiplying both sides of \eqref{equ:F-differential} by $\psi$ and integrating by parts in space, we obtain
\begin{align}
 &\int_{B_2}\lambda\eta^2F^bF_t d\mu+b\int_{B_2}\lambda\eta^2F^{b-1}|\nabla F|^2 d\mu\notag\\
 &\quad+2\int_{B_2}\lambda\eta F^b\langle\nabla\eta,\nabla F\rangle d\mu+\alpha(1-\alpha)\int_{B_2}\lambda\eta^2HF^{b+1} d\mu\notag\\
 &\qquad\leq2(1-\alpha)\int_{B_2}\lambda\eta^2F^b \langle\nabla f,\nabla F\rangle d\mu+2\int_{B_2}\mathcal V\lambda\eta^2F^{b+1} d\mu.\label{equ:tested-F}
\end{align}
The spatial cutoff term satisfies
\begin{align}\label{equA1}
 2\int_{B_2}\lambda\eta F^b\langle\nabla\eta,\nabla F\rangle d\mu&\ge -2\int_{B_2}\lambda\eta F^b |\nabla\eta| |\nabla F| d\mu\notag\\
 &\ge -\frac b4\int_{B_2}\lambda\eta^2F^{b-1}|\nabla F|^2 d\mu-\frac4b\int_{B_2}\lambda F^{b+1}|\nabla\eta|^2 d\mu.
\end{align}
For the first term on the right-hand side of \eqref{equ:tested-F}, Young's inequality with coefficients $b/4$ and $4/b$ gives
\begin{align}\label{equA2}
 2(1-\alpha)\int_{B_2}\lambda\eta^2F^b\langle\nabla f,\nabla F\rangle d\mu
 &\leq2(1-\alpha)\int_{B_2}\lambda\eta^2F^bH^{1/2}|\nabla F| d\mu\notag\\
 &\leq\frac b4\int_{B_2}\lambda\eta^2F^{b-1}|\nabla F|^2 d\mu+\frac{4(1-\alpha)^2}{b}\int_{B_2}\lambda\eta^2HF^{b+1} d\mu.
\end{align}
The time derivative is
\begin{align}\label{equA3}
 \int_{B_2}\lambda\eta^2F^bF_t d\mu
 &=\frac1{b+1}\frac{d}{dt}\int_{B_2}\lambda\eta^2F^{b+1} d\mu-\frac1{b+1}\int_{B_2}\lambda'\eta^2F^{b+1} d\mu.
\end{align}
In particular, integration from an initial time $a$ to a variable terminal time $\ell$ gives the boundary term
\begin{equation*}
 \frac1{b+1}\left[\int_{B_2}\lambda\eta^2F^{b+1} d\mu\right]_{t=a}^{t=\ell}.
\end{equation*}
We take $\ell\leq0$ and choose $\lambda$ to vanish on a neighborhood of the initial endpoint $-\alpha$. 
Integration may therefore start at some $a>-\alpha$ where $\lambda=0$ and be extended down to $-\alpha$, so no value or trace of $u$ at $t=-\alpha$ is required.
Combining \eqref{equA1}--\eqref{equA3}, we find
\begin{align}\label{equA4}
 &\frac1{b+1}\frac{d}{dt}\int_{B_2}\lambda\eta^2F^{b+1} d\mu+\frac b2\int_{B_2}\lambda\eta^2F^{b-1}|\nabla F|^2 d\mu+\left(\alpha(1-\alpha)-\frac{4(1-\alpha)^2}{b}\right)\int_{B_2}\lambda\eta^2HF^{b+1} d\mu\notag\\
 &\qquad\leq\frac1{b+1}\int_{B_2}|\lambda'|\eta^2F^{b+1} d\mu+\frac4b\int_{B_2}\lambda F^{b+1}|\nabla\eta|^2 d\mu+2\int_{B_2}\mathcal V\lambda\eta^2F^{b+1} d\mu.
\end{align}
By \eqref{equ:b-condition},
\begin{equation*}
 \frac{4(1-\alpha)^2}{b}\leq\frac{\alpha(1-\alpha)}2, \qquad \alpha(1-\alpha)-\frac{4(1-\alpha)^2}{b}\ge \frac{\alpha(1-\alpha)}2.
\end{equation*}
Multiplying by $b+1$ therefore gives
\begin{align}\label{equA5}
 &\frac{d}{dt}\int_{B_2}\lambda\eta^2F^{b+1} d\mu +\frac{b(b+1)}2\int_{B_2}\lambda\eta^2F^{b-1}|\nabla F|^2 d\mu+\frac{(b+1)\alpha(1-\alpha)}2\int_{B_2}\lambda\eta^2HF^{b+1} d\mu\notag\\
 &\qquad\leq\int_{B_2}|\lambda'|\eta^2F^{b+1} d\mu+\frac{4(b+1)}b\int_{B_2}\lambda F^{b+1}|\nabla\eta|^2 d\mu+2(b+1)\int_{B_2}\mathcal V\lambda\eta^2F^{b+1} d\mu.
\end{align}

Set $w=\lambda^{1/2}\eta F^{(b+1)/2}$. Then
\begin{align}\label{equB}
 \int_{B_2}|\nabla w|^2 d\mu
 &=\int_{B_2}\lambda\left|F^{(b+1)/2}\nabla\eta+\frac{b+1}{2}\eta F^{(b-1)/2}\nabla F\right|^2 d\mu\notag\\
 &\leq2\int_{B_2}\lambda F^{b+1}|\nabla\eta|^2 d\mu +\frac{(b+1)^2}{2}\int_{B_2}\lambda\eta^2F^{b-1}|\nabla F|^2 d\mu,\notag\\
 \frac{b(b+1)}2\int_{B_2}\lambda\eta^2F^{b-1}|\nabla F|^2 d\mu
 &\ge \frac b{b+1}\int_{B_2}|\nabla w|^2 d\mu-\frac{2b}{b+1}\int_{B_2}\lambda F^{b+1}|\nabla\eta|^2 d\mu\notag\\
 &\ge \frac12\int_{B_2}|\nabla w|^2 d\mu-\frac{2b}{b+1}\int_{B_2}\lambda F^{b+1}|\nabla\eta|^2 d\mu.
\end{align}
Since $H\ge  F$, $1-\alpha\ge 1/2$, and $4(b+1)/b+2b/(b+1)\leq10$, it follows that
\begin{align}\label{equC}
 &\frac{d}{dt}\int_{B_2}\lambda\eta^2F^{b+1} d\mu+\frac12\int_{B_2}|\nabla w|^2 d\mu+\frac{(b+1)\alpha}{4}\int_{B_2}\lambda\eta^2F^{b+2} d\mu\notag\\
 &\qquad\leq\int_{B_2}|\lambda'|\eta^2F^{b+1} d\mu+10\int_{B_2}\lambda F^{b+1}|\nabla\eta|^2 d\mu+2(b+1)\int_{B_2}\mathcal V\lambda\eta^2F^{b+1} d\mu.
\end{align}
Integrating \eqref{equC} from $a$ to $\ell\leq0$, where $a<\ell$ and $\lambda(a)=0$, gives
\begin{align*}
 &\left.\int_{B_2}\lambda\eta^2F^{b+1} d\mu\right|_{t=\ell}+\frac12\int_a^\ell\int_{B_2}|\nabla w|^2 d\mu dt+\frac{(b+1)\alpha}{4}\int_a^\ell\int_{B_2}\lambda\eta^2F^{b+2} d\mu dt\\
 &\quad\leq\int_a^\ell\int_{B_2}\bigl(|\lambda'|\eta^2+10\lambda|\nabla\eta|^2+2(b+1)\mathcal V\lambda\eta^2\bigr)F^{b+1} d\mu dt.
\end{align*}
Taking the supremum over $\ell$ bounds the first integral, and taking $\ell=0$ bounds the two space--time integrals. 
Adding these bounds yields
\begin{align}\label{equD}
 \sup_{a\leq\ell\leq0}\int_{B_2}\lambda(\ell)\eta^2F(\cdot,\ell)^{b+1} d\mu
&+\frac12\int_a^0\int_{B_2}|\nabla w|^2 d\mu dt+\frac{(b+1)\alpha}{4}\int_a^0\int_{B_2}\lambda\eta^2F^{b+2} d\mu dt\notag\\
&\quad\leq2\int_a^0\int_{B_2}\bigl(|\lambda'|\eta^2+10\lambda|\nabla\eta|^2+2(b+1)\mathcal V\lambda\eta^2\bigr)F^{b+1} d\mu dt.
\end{align}
The cutoff need only vanish at the initial time. If it is extended with compact support after $0$, its derivative after $0$ does not enter this calculation.

For the following Sobolev and interpolation calculations only, define
\begin{equation*}
 Y(t)=\int_{B_2}w^2 d\mu
     =\int_{B_2}\lambda\eta^2F^{b+1} d\mu.
\end{equation*}
Let $\chi=(n+2)/n$. H\"older's inequality and \eqref{eq:unit-sobolev} give, at each time,
\begin{align}
 \int_{B_2}|w|^{2\chi} d\mu
 &\leq\left(\int_{B_2}|w|^{2n/(n-2)} d\mu\right)^{(n-2)/n}\left(\int_{B_2}w^2 d\mu\right)^{2/n}\notag\\
 &\leq S V^{-2/n}\bigl(\int_{B_2}|\nabla w|^2 d\mu+Y(t)\bigr)Y(t)^{2/n}.
\end{align}
Integrating in time and taking the $1/\chi$ power, we obtain
\begin{align}\label{equE}
 &\left(\int_a^0\int_{B_2}\lambda^\chi\eta^{2\chi}F^{(b+1)\chi} d\mu dt\right)^{1/\chi}\notag\\
 &\qquad\leq S^{1/\chi}V^{-2/(n\chi)}\left(\sup_{a\leq t\leq0}Y(t)\right)^{2/(n\chi)}\left(\int_a^0(\int_{B_2}|\nabla w|^2 d\mu+Y(t)) dt\right)^{1/\chi}.
\end{align}
The two exponents on the right add to one. Also, $\int_a^0Y dt\leq\alpha\sup Y$ when $a\ge -\alpha$.
This form of the parabolic Sobolev inequality will be used both for the initial integral bound and for the iteration.

We now estimate the curvature term in \eqref{equC} at each fixed time via spatial interpolation before integrating the energy inequality.
Since the metric is fixed, $\mathcal V$ and its normalized $L^p$ norm are independent of time. Put
\begin{equation*}
 \mathcal K=\left(\frac1V\int_{B_2}\mathcal V^p d\mu\right)^{1/p}, \qquad \theta=\frac{n}{2p}\in(0,1),\qquad \sigma=\frac1{1-\theta}=\frac{2p}{2p-n}.
\end{equation*}
H\"older's inequality gives
\begin{align}
 \int_{B_2}\mathcal V\lambda\eta^2F^{b+1} d\mu
 &=\int_{B_2}\mathcal Vw^2 d\mu\notag\\
 &\leq\left(\int_{B_2}\mathcal V^p d\mu\right)^{1/p}\left(\int_{B_2}|w|^{2p/(p-1)} d\mu\right)^{(p-1)/p}. \label{equ:Ric-Holder}
\end{align}
The interpolation here is between the spatial exponents $2$ and $2n/(n-2)$. Indeed,
\begin{equation*}
 \frac{p-1}{p}=(1-\theta)+\theta\frac{n-2}{n}.
\end{equation*}
To see the interpolation directly, define
\begin{equation*}
 |w|^{2p/(p-1)}=(|w|^2)^{\frac{p(1-\theta)}{p-1}}(|w|^{2n/(n-2)})^{\frac{p\theta(n-2)}{n(p-1)}}.
\end{equation*}
The two exponents on the right add to one. A further application of H\"older's inequality consequently yields
\begin{align}
 \left(\int_{B_2}|w|^{2p/(p-1)} d\mu\right)^{(p-1)/p}
 &\leq\left(\int_{B_2}w^2 d\mu\right)^{1-\theta}\left(\int_{B_2}|w|^{2n/(n-2)} d\mu\right)^{\theta(n-2)/n}\notag\\
 &\leq Y^{1-\theta}\left[S V^{-2/n}\left(\int_{B_2}|\nabla w|^2 d\mu+Y\right)\right]^\theta.
 \label{equ:Ric-interpolation}
\end{align}
Combining \eqref{equ:Ric-Holder} and \eqref{equ:Ric-interpolation}, and using $1/p-2\theta/n=0$, we obtain
\begin{align}\label{Ric}
 \int_{B_2}\mathcal Vw^2 d\mu
 &\leq V^{1/p}\mathcal K  Y^{1-\theta}\left[S V^{-2/n}\left(\int_{B_2}|\nabla w|^2 d\mu+Y\right)\right]^\theta\notag\\
 &=S^\theta\mathcal K\left(\int_{B_2}|\nabla w|^2 d\mu+Y\right)^\theta Y^{1-\theta}\leq S^\theta\mathcal K \left(\left(\int_{B_2}|\nabla w|^2 d\mu\right)^\theta Y^{1-\theta}+Y\right).
\end{align}
Thus all volume powers cancel in the curvature form bound.
For $c\ge 0$ and $\varepsilon>0$, weighted Young's inequality gives
\begin{align*}
 c\left(\int_{B_2}|\nabla w|^2 d\mu\right)^\theta Y^{1-\theta}&=\left(\frac{\varepsilon}{\theta}\int_{B_2}|\nabla w|^2 d\mu\right)^\theta\left[c^{1/(1-\theta)}\left(\frac\theta\varepsilon\right)^{\theta/(1-\theta)}Y\right]^{1-\theta}\\
 &\leq\varepsilon\int_{B_2}|\nabla w|^2 d\mu+(1-\theta)\theta^{\theta/(1-\theta)}\varepsilon^{-\theta/(1-\theta)}c^{1/(1-\theta)}Y.
\end{align*}
Apply this with $c=2(b+1)S^\theta\mathcal K$ and $\varepsilon=1/4$. In particular, with
\begin{equation*}
 C_\theta=(1-\theta)\theta^{\theta/(1-\theta)}, \qquad C_1=C_\theta4^{\theta/(1-\theta)}2^\sigma S^{\theta\sigma},
\end{equation*}
we have
\begin{equation*}
 2(b+1)\int_{B_2}\mathcal Vw^2 d\mu\leq\frac14\int_{B_2}|\nabla w|^2 d\mu+\left[2S^\theta(b+1)\mathcal K+C_1((b+1)\mathcal K)^\sigma\right]Y.
\end{equation*}
Since $(b+1)\mathcal K\leq1+((b+1)\mathcal K)^\sigma$, it follows that
\begin{align}
 2(b+1)\int_{B_2}\mathcal Vw^2 d\mu
 &\leq\frac14\int_{B_2}|\nabla w|^2 d\mu+C\left[(b+1)\mathcal K +((b+1)\mathcal K)^\sigma\right]Y\notag\\
 &\leq\frac14\int_{B_2}|\nabla w|^2 d\mu+C_0\left[1+((b+1)\mathcal K)^\sigma\right]Y.
 \label{equ:Ric-absorbed}
\end{align}
One may take $C_0=2S^\theta+C_1$, which depends only on $n,p,S$. The condition $p>n/2$ is exactly
$\theta<1$ in Young's inequality. 
Since $\mathcal K$ is independent of time, \eqref{equ:Ric-absorbed} holds throughout the cylinder with the same coefficient, independent of the length of the time interval.

Substituting \eqref{equ:Ric-absorbed} into \eqref{equC}, and then integrating from $a$ to $\ell\leq0$, gives
\begin{align}\label{equ 4.24}
 &\left.\int_{B_2}\lambda\eta^2F^{b+1} d\mu\right|_{t=\ell}+\frac14\int_a^\ell\int_{B_2}|\nabla(\lambda^{1/2}\eta F^{(b+1)/2})|^2 d\mu dt+\frac{(b+1)\alpha}{4}\int_a^\ell\int_{B_2}\lambda\eta^2F^{b+2} d\mu dt\notag\\
 &\quad\leq\int_a^\ell\int_{B_2}
 \left\{|\lambda'|\eta^2+10\lambda|\nabla\eta|^2+C_0\left[1+((b+1)\mathcal K)^\sigma\right]\lambda\eta^2\right\}F^{b+1} d\mu dt.
\end{align}
Taking the time supremum and bounding the integrated terms separately, as in \eqref{equD}, costs only a factor of two. 
The universal constant $C_0=C_0(n,p,S)$ in \eqref{equ 4.24} is independent of $\alpha$, $b$, $A$, and $u$, while the remaining parameter dependence is displayed explicitly.
The powers used here have $b>1$, so the tests extend across $F=0$ without division by $F$. Spatial Lipschitz cutoffs are justified by approximation.

Using a power-cutoff argument, we next obtain the initial integral bound while keeping the curvature, time-cutoff, and spatial-cutoff terms separate. 
Set
\begin{equation}\label{eq:b0-choice}
 b_0=\left\lceil\frac{16}{\alpha}\right\rceil,\qquad
 q=b_0+1,\qquad b_1=\chi(b_0+1),\qquad d=\frac{q\alpha}{4}.
\end{equation}
Then
\begin{equation}\label{eq:b0-bounds}
 \frac{16}{\alpha}\leq q\leq\frac{17}{\alpha},\qquad 4\leq d\leq\frac{17}{4}.
\end{equation}
In particular, the condition on $b$ in the energy inequality holds with $b=b_0$.

\begin{lemma}\label{lem7}
Suppose that $\mathcal K\leq K_*$, where $K_*$ is a fixed upper bound for the normalized $L^p$ norm of $\mathcal V$ on $B_2$. There is a constant $C=C(n,p,S,K_*)$, independent of $\alpha$, such that
\begin{equation}\label{eq:first-integral}
 \Vert F_\alpha\Vert_{L^{b_1}(B_{3/2}\times(-3\alpha/4,0],d\mu dt)}
 \leq C V^{1/b_1}\bigl(\alpha^{-2}+\mathcal K^\sigma\alpha^{-\sigma}\bigr),
 \qquad V=\mu(B_2).
\end{equation}
\end{lemma}
\begin{proof}
Using \eqref{eq:time-cutoff} with $s=0$, $R=1$, $\tau'=7\alpha/8$, and $\tau=3\alpha/4$, choose a smooth time cutoff $\tilde{\lambda}$ such that $0\le\tilde{\lambda}\le 1$,
\begin{equation*}
\tilde{\lambda}(t)=0 \quad (t\le -7\alpha/8), \qquad
\tilde{\lambda}(t)=1 \quad (t\ge -3\alpha/4), \qquad 
0\le \tilde{\lambda}'\le C/\alpha,
\end{equation*}
and choose a spatial cutoff $\tilde{\eta}\in \mathrm{Lip}_c(B_{7/4})$ with $0\le\tilde{\eta}\le 1$, $\tilde{\eta}=1$ on $B_{3/2}$, and $|\nabla\tilde{\eta}|\le C$.
As in the power-cutoff argument, take
\begin{equation}\label{eq:power-cutoffs}
 \lambda=\widetilde\lambda^{q+1},\qquad
 \eta=\widetilde\eta^{q+1},\qquad
 W=\widetilde\lambda\widetilde\eta^2F_\alpha.
\end{equation}
The damping term has exactly the required power:
\begin{equation*}
 \lambda\eta^2F_\alpha^{q+1}=W^{q+1}.
\end{equation*}
Furthermore,
\begin{align}
 |\lambda'|\eta^2F_\alpha^q
 &=(q+1)|\widetilde\lambda'|\widetilde\lambda^q\widetilde\eta^{2(q+1)}F_\alpha^q
 \leq\frac{C(q+1)}\alpha W^q,\label{eq:time-power}\\
 \lambda|\nabla\eta|^2F_\alpha^q
 &=(q+1)^2\widetilde\lambda^{q+1}\widetilde\eta^{2q}|\nabla\widetilde\eta|^2F_\alpha^q
 \leq C(q+1)^2W^q,\label{eq:space-power}\\
 \lambda\eta^2F_\alpha^q&\leq W^q.\label{eq:potential-power}
\end{align}
Thus the three terms on the right of \eqref{equ 4.24}, integrated to any $\ell\in(-\alpha,0]$, are bounded respectively by
\begin{equation*}
 a_1\int_{-\alpha}^{\ell}\int_{B_2}W^q,\qquad
 a_2\int_{-\alpha}^{\ell}\int_{B_2}W^q,\qquad
 a_3\int_{-\alpha}^{\ell}\int_{B_2}W^q,
\end{equation*}
where we may choose
\begin{equation}\label{eq:three-coefficients}
 a_1=C\frac{q+1}{\alpha},\qquad
 a_2=C(q+1)^2,\qquad
 a_3=C\bigl[1+(q\mathcal K)^\sigma\bigr],\qquad
 \mathcal{A}=a_1+a_2+a_3.
\end{equation}
Space--time integrals are taken with respect to $d\mu dt$, whereas spatial integrals at a fixed time are taken with respect to $d\mu$.

For any $a>0$ and $z\ge 0$, splitting into the two cases $z>6a/d$ and $z\le 6a/d$ yields the elementary pointwise inequality
\begin{equation*}
a z^q \le \frac{d}{6} z^{q+1} + a\left(\frac{6a}{d}\right)^q.
\end{equation*}
Applying this pointwise with $z=W$ and $a=a_i$ ($i\in\{1,2,3\}$), and integrating over $B_2\times(-\alpha,l]$ (whose space-time measure is $(l+\alpha)V\le \alpha V$), we obtain
\begin{equation}\label{eq:3.31}
a_i \int_{-\alpha}^l\int_{B_2} W^q d\mu dt \le \frac{d}{6}\int_{-\alpha}^l\int_{B_2} W^{q+1}  d\mu  dt+ \alpha V  a_i\left(\frac{6a_i}{d}\right)^q, \qquad i=1,2,3.
\end{equation}
Summing over $i\in\{1,2,3\}$, the three absorptions consume exactly one half of the damping term in \eqref{equ 4.24}. Moreover,
\begin{equation*}
\sum_{i=1}^3 a_i\left(\frac{6a_i}{d}\right)^q
= \left(\frac{6}{d}\right)^q \sum_{i=1}^3 a_i^{q+1}
\le \left(\frac{6}{d}\right)^q \mathcal{A}^{q+1}
= \frac{d}{6}\left(\frac{6\mathcal{A}}{d}\right)^{q+1}
\le \frac{d}{2}\left(\frac{6\mathcal{A}}{d}\right)^{q+1}.
\end{equation*}
Using these cutoffs and \eqref{eq:3.31} in \eqref{equ 4.24}, we obtain, for every $l\in(-\alpha,0]$,
\begin{equation}\label{eq:3.32}
\int_{B_2} \lambda\eta^2 F_\alpha^q d\mu\Big|_{t=l}+\frac{1}{4}\int_{-\alpha}^l\int_{B_2} |\nabla(\lambda^{1/2}\eta F_\alpha^{q/2})|^2 d\mu dt+\frac{d}{2}\int_{-\alpha}^l\int_{B_2} W^{q+1} d\mu dt
\le \frac{d}{2}\alpha V\left(\frac{6\mathcal{A}}{d}\right)^{q+1}.
\end{equation}
Taking $\ell=0$ controls the gradient integral, while allowing $\ell$ to vary controls the time supremum. Since $d$ is bounded above and below by \eqref{eq:b0-bounds},
\begin{align}\label{eq:first-energy}
 &\sup_{-\alpha<\ell\leq0}\int_{B_2}\lambda(\ell)\eta^2F_\alpha(\cdot,\ell)^q d\mu+\int_{-\alpha}^{0}\int_{B_2}|\nabla(\lambda^{1/2}\eta F_\alpha^{q/2})|^2 d\mu dt
 \leq C\alpha V\left(\frac{6\mathcal{A}}{d}\right)^{q+1}.
\end{align}
Here we apply \eqref{equE} with $w=\lambda^{1/2}\eta F_\alpha^{q/2}$.
Its zero-order integral satisfies
\begin{equation*}
 \int_{-\alpha}^0\int_{B_2}\lambda\eta^2F_\alpha^q d\mu dt
 \leq\alpha\sup_{-\alpha<\ell\leq0}\int_{B_2}\lambda(\ell)\eta^2F_\alpha(\cdot,\ell)^q d\mu,
 \qquad \alpha\leq1.
\end{equation*}
Applying the parabolic Sobolev inequality \eqref{equE} therefore gives
\begin{equation}\label{equG}
 \left(\int_{B_{3/2}\times(-3\alpha/4,0]}F_\alpha^{q\chi}\right)^{1/\chi}
 \leq C V^{-2/(n\chi)}\alpha V\left(\frac{6\mathcal{A}}{d}\right)^{q+1}.
\end{equation}
Take the $1/q$ power and use $1-2/(n\chi)=1/\chi$ to obtain
\begin{equation*}
 \Vert F_\alpha\Vert_{L^{b_1}}
 \leq C^{1/q}\alpha^{1/q}V^{1/b_1}\left(\frac{6\mathcal{A}}{d}\right)^{1+1/q}.
\end{equation*}
Since $q\alpha\in[16,17]$, $q+1\leq2q$, and $d=q\alpha/4$,
\begin{align*}
 \frac{a_1}{d}&\leq C\frac{q+1}{q\alpha^2}\leq C\alpha^{-2},\\
 \frac{a_2}{d}&\leq C\frac{(q+1)^2}{q\alpha}\leq C\frac q\alpha\leq C\alpha^{-2},\\
 \frac{a_3}{d}&\leq C\frac{1+(q\mathcal K)^\sigma}{q\alpha}\leq C\left(1+\mathcal K^\sigma\alpha^{-\sigma}\right).
\end{align*}
Consequently,
\begin{equation*}
 \frac{\mathcal{A}}{d}\leq C\bigl(\alpha^{-2}+\mathcal K^\sigma\alpha^{-\sigma}\bigr),
 \qquad\frac{\mathcal{A}}{d}\leq C(n,p,S,K_*)q^{\max\{2,\sigma\}}.
\end{equation*}
In particular $(6\mathcal{A}/d)^{1/q}$ is bounded independently of $\alpha$, because
$\sup_{q\ge 1}q^{1/q}<\infty$. Also $\alpha^{1/q}\leq1$.
These observations prove \eqref{eq:first-integral}.
\end{proof}

With the curvature term absorbed, we now iterate using the parabolic exponent $\chi=(n+2)/n$. Return to \eqref{equ 4.24} and discard its nonnegative damping term. For a test exponent $b+1$ and a cutoff supported on $Q'$, equal to one on $Q\subset Q'$, put
\begin{equation*}
 A_b=\Vert\lambda'\Vert_\infty+\Vert\nabla\eta\Vert_\infty^2+1+\bigl((b+1)\mathcal K\bigr)^\sigma.
\end{equation*}
Integrating in time and taking the supremum of the first integral gives
\begin{equation*}
 \sup_t\int\lambda\eta^2F_\alpha^{b+1}+\int_{Q'}|\nabla(\lambda^{1/2}\eta F_\alpha^{(b+1)/2})|^2\leq C A_b\int_{Q'}F_\alpha^{b+1}.
\end{equation*}
Together with \eqref{equE}, this yields the recurrence
\begin{equation}\label{equH}
 \Vert F_\alpha\Vert_{L^{(b+1)\chi}(Q)}\leq\bigl(CS^{1/\chi}A_b\bigr)^{1/(b+1)}V^{-2/(n(b+1)\chi)}\Vert F_\alpha\Vert_{L^{b+1}(Q')}.
\end{equation}
In particular, the coefficient involving the testing exponent stays inside the $1/(b+1)$ power.

For $k\ge 1$, choose
\begin{align}\label{eq:iteration-sequences}
 b_k&=(b_0+1)\chi^k, &
 R_k&=1+2^{-k}, &
 \tau_k&=\alpha\left(\frac14+2^{-k}\right), &
 Q_k&=B_{R_k}\times(-\tau_k,0].
\end{align}
Using \eqref{eq:time-cutoff} with $s=0$, $R=1$, $\tau'=\tau_k$, and $\tau=\tau_{k+1}$, choose a smooth time cutoff $\lambda_k$ with $\lambda_k=0$ for $t\le -\tau_k$ and $\lambda_k=1$ for $t\ge -\tau_{k+1}$, together with a spatial cutoff $\eta_k\in \mathrm{Lip}_c(B_{R_k})$ equal to one on $B_{R_{k+1}}$. They satisfy
\begin{equation*}
0\le \lambda_k,\eta_k\le 1, \qquad
|\lambda_k'|\le C\alpha^{-1}2^k, \qquad
|\nabla\eta_k|\le C 2^k.
\end{equation*}
Taking $b+1=b_k$ in \eqref{equH}, we find
\begin{align}\label{eq:iteration-step}
 \Vert F_\alpha\Vert_{L^{b_{k+1}}(Q_{k+1})}&\leq a_{4,k}^{1/b_k}V^{-2/(nb_{k+1})} \Vert F_\alpha\Vert_{L^{b_k}(Q_k)},\\
a_{4,k}&=CS^{1/\chi}\left[\alpha^{-1}4^k+(b_k\mathcal K)^\sigma\right].\notag
\end{align}
The constants $a_{4,k}$ need not be bounded in $k$. Their powers are summable in the iteration. 
In fact, since $\alpha^{-1}\leq(b_0+1)/16$ and $\mathcal K\leq K_*$,
\begin{equation*}
 a_{4,k}\leq A_*b_1^\sigma\Lambda^k,\qquad
 \Lambda=\max\{4,\chi^\sigma\},\qquad A_*=A_*(n,p,S,K_*).
\end{equation*}
Setting $q=b_0+1$ and $z=\chi^{-1}=n/(n+2)$, we use
\begin{equation*}
 \sum_{k=1}^\infty z^k=\frac{z}{1-z}=\frac{n}{2},
 \qquad\sum_{k=1}^\infty kz^k=\frac{z}{(1-z)^2}=\frac{n(n+2)}4.
\end{equation*}
The relevant geometric series are
\begin{align}\label{eq:iteration-series}
 \sum_{k=1}^\infty\frac1{b_k}
 &=\frac{n}{2(b_0+1)},&
 \sum_{k=1}^\infty\frac{k}{b_k}
 &=\frac{n(n+2)}{4(b_0+1)},&
 \frac2n\sum_{k=1}^\infty\frac1{b_{k+1}}&=\frac1{b_1}.
\end{align}
%Consequently,
%\begin{align*}
% \prod_{k=1}^\infty a_{4,k}^{1/b_k}
% &\leq (A_*b_1^\sigma)^{\frac{n}{2(b_0+1)}}\Lambda^{\frac{n(n+2)}{4(b_0+1)}}\leq C(n,p,S,K_*).
%\end{align*}
%Indeed, after increasing $A_*$ to be at least one,
%\begin{equation*}
%% \log\prod_{k=1}^\infty a_{4,k}^{1/b_k}
% \leq\frac{n}{2q}\bigl[\log A_*+\sigma\log(q\chi)\bigr]+\frac{n(n+2)}{4q}\log\Lambda,
%\end{equation*}
%which is uniformly bounded since $q\ge 1$ and $(\log q)/q\leq1/e$.
%For a finite iteration, \eqref{eq:iteration-step} gives
%\begin{equation*}
% \Vert F_\alpha\Vert_{L^{b_{N+1}}(Q_{N+1})}
% \leq\left(\prod_{k=1}^N a_{4,k}^{1/b_k}\right) V^{-\frac2n\sum_{k=1}^N1/b_{k+1}}\Vert F_\alpha\Vert_{L^{b_1}(Q_1)}.
%\end{equation*}
Increasing $A_*=A_*(n,p,S,K_*)$ if necessary so that $A_*\ge 1$, every factor $A_* b_1^\sigma \Lambda^k$ is at least $1$. Hence, for every integer $N\ge 1$,
\begin{equation*}
\prod_{k=1}^N a_{4,k}^{1/b_k}
\le \prod_{k=1}^N \left(A_* b_1^\sigma \Lambda^k\right)^{1/b_k}
\le \prod_{k=1}^\infty \left(A_* b_1^\sigma \Lambda^k\right)^{1/b_k}
=\left(A_* b_1^\sigma\right)^{\frac{n}{2(b_0+1)}}\Lambda^{\frac{n(n+2)}{4(b_0+1)}}.
\end{equation*}
Taking logarithms gives
\begin{equation*}
\log\prod_{k=1}^N a_{4,k}^{1/b_k}
\le\frac{n}{2q}\bigl[\log A_* + \sigma\log(q\chi)\bigr]+\frac{n(n+2)}{4q}\log\Lambda
\le C(n,p,S,K_*),
\end{equation*}
uniformly in $\alpha$ and $N$, since $q=b_0+1\ge 1$ and $(\log q)/q\le 1/e$. 
Iterating \eqref{eq:iteration-step} finitely many times yields
\begin{equation*}
\|F_\alpha\|_{L^{b_{N+1}}(Q_{N+1})}
\le \left(\prod_{k=1}^N a_{4,k}^{1/b_k}\right)V^{-\frac{2}{n}\sum_{k=1}^N \frac{1}{b_{k+1}}}\|F_\alpha\|_{L^{b_1}(Q_1)}
\le C  V^{-\frac{2}{n}\sum_{k=1}^N \frac{1}{b_{k+1}}}\|F_\alpha\|_{L^{b_1}(Q_1)}.
\end{equation*}
Restricting the left-hand side to the fixed limiting cylinder $B_1\times(-\alpha/4,0]\subset Q_{N+1}$ and letting $N\to\infty$, we use $\frac{2}{n}\sum_{k=1}^N \frac{1}{b_{k+1}}\to \frac{1}{b_1}$ to obtain
\begin{equation}\label{equJ}
 \Vert F_\alpha\Vert_{L^\infty(B_1\times(-\alpha/4,0])}
 \leq C V^{-1/b_1}\Vert F_\alpha\Vert_{L^{b_1}(Q_1)}.
\end{equation}
%One can first take the $L^{b_k}$ norms on the fixed limiting cylinder and then let $k\to\infty$; its finite measure gives the essential supremum. 
Here the finite measure of $B_1\times(-\alpha/4,0]$ ensures that the $L^{b_{N+1}}$ norm converges to the essential supremum, and smoothness gives the same bound at every point, including the terminal time.

Combining Lemma~\ref{lem7} and \eqref{equJ}, the volume powers cancel, and we obtain
\begin{equation}\label{eq:unit-bound}
 \Vert F_\alpha\Vert_{L^\infty(B_1\times(-\alpha/4,0])}
 \leq C\bigl(\alpha^{-2}+\mathcal K^\sigma\alpha^{-\sigma}\bigr).
\end{equation}
\phantomsection\label{sec:scaling}
We now prove Theorem~\ref{thm:main}. Choose $\kappa(n,p)>0$ no larger than the thresholds in Theorems~\ref{Vol} and \ref{Sob-ineq}, and no larger than one. 
Fix $(x,t)\in B_R(x_0)\times(0,T]$. For a constant $0<\alpha\leq 1/2$ set
\begin{equation}\label{eq:choose-radius}
 r=\min\left\{\frac R4,\sqrt{\frac{t}{2\alpha}}\right\}.
\end{equation}
The cylinder $B_{2r}(x)\times[t-\alpha r^2,t]$ is contained in
$B_{3R/2}(x_0)\times[t/2,t]$. In particular, $u\leq A_t$ there. In the following application take $A=A_t$ as a fixed number.

Set $\widehat g=r^{-2}g$ and $\widehat u(y,s)=u(y,t+r^2s)$. Then
\begin{align*}
 B_2^{\widehat g}(x)&=B_{2r}^g(x),&
 d\mu_{\widehat g}&=r^{-n}d\mu_g,&
 \Delta_{\widehat g}&=r^2\Delta_g,\\
 \partial_s\widehat u&=r^2\partial_tu=\Delta_{\widehat g}\widehat u,&
 |\nabla_{\widehat g}\log\widehat u|_{\widehat g}^2
 &=r^2|\nabla_g\log u|_g^2,&
 \widehat{\mathcal V}&=r^2\mathcal V.
\end{align*}
Thus $\widehat F_\alpha(y,s)=r^2F_\alpha(y,t+r^2s)$, and
\begin{align*}
 \widehat{\mathcal K}
 =\left(\frac{\int_{B_{2r}}(r^2\mathcal V)^p r^{-n} d\mu_g}{r^{-n}\mu_g(B_{2r})}\right)^{1/p}
 =r^2\left(\avint_{B_{2r}}\mathcal V^p d\mu_g\right)^{1/p}
=\frac14 k(x,p,2r)\leq C(n,p)\kappa.
\end{align*}
More precisely, \eqref{eq:curvature-scale} gives
$\widehat{\mathcal K}\leq(2^{1/p}/4)(2r/R_0)^{2-n/p}\kappa\leq1$,
since $2r\leq R_0$, $p>n/2$ and $\kappa\leq1$.
Thus we may take $K_*=1$ in Lemma~\ref{lem7}. Note that this fixed upper bound for the rescaled curvature norm is distinct from the smallness threshold $\kappa(n,p)$.
%Theorem~\ref{Sob-ineq} supplies $S$ depending only on $n,p$. We may therefore apply \eqref{eq:unit-bound} on $B_2^{\widehat g}(x)\times(-\alpha,0]$. 
Moreover, under the rescaled metric $\hat{g}=r^{-2}g$, the scale $\hat{R}_0:=R_0/r$ satisfies $\hat{R}_0 \ge 4R_0/R \ge 8 > 2$ and $k^{\hat{g}}(p,\hat{R}_0)=k^g(p,R_0)\le \kappa\le \kappa_s(n,p)$. 
Applying Theorem~\ref{Sob-ineq} on $B_2^{\hat{g}}(x)$ therefore yields \eqref{eq:unit-sobolev} with $S=4C_S(n,p)$ depending only on $n$ and $p$. 
Hence we may apply \eqref{eq:unit-bound} on $B_2^{\hat{g}}(x)\times(-\alpha,0]$.
Returning to the original scale gives
\begin{equation}\label{eq:scaled-log}
 F_\alpha(x,t)\leq Cr^{-2}\bigl[\alpha^{-2}+k(x,p,2r)^\sigma\alpha^{-\sigma}\bigr].
\end{equation}
The spatial and temporal terms satisfy
\begin{equation*}
 r^{-2}\alpha^{-2}
 =\max\left\{\frac{16\alpha^{-2}}{R^2},\frac{2\alpha^{-1}}t\right\}
 \leq\frac{16\alpha^{-2}}{R^2}+\frac{2\alpha^{-1}}t.
\end{equation*}
For the curvature term, \eqref{eq:curvature-scale} and
$\sigma(2-n/p)=2$ give
\begin{align*}
 r^{-2}k(x,p,2r)^\sigma\alpha^{-\sigma}
 &\leq 2^{\sigma/p}r^{-2} \left(\frac{2r}{R_0}\right)^{\sigma(2-n/p)} k(p,R_0)^\sigma\alpha^{-\sigma}=2^{2+\sigma/p}\frac{k(p,R_0)^\sigma}{R_0^2}\alpha^{-\sigma}.
\end{align*}
Substitution into \eqref{eq:scaled-log} yields
\begin{equation}\label{eq:scaled-bound}
 F_\alpha(x,t)\leq C\left[\frac{\alpha^{-2}}{R^2}+\frac{\alpha^{-1}}t+\frac{k(p,R_0)^\sigma}{R_0^2}\alpha^{-\sigma}\right].
\end{equation}
This proves the parameter estimate in Theorem~\ref{thm:main}, uniformly for $0<\alpha\leq1/2$.
To obtain the logarithmic form, choose
\begin{equation}\label{eq:choose-alpha}
 \alpha=\min\left\{\frac12,\frac1{L(x,t)}\right\}.
\end{equation}
Then $\alpha(L-1)\leq1$ and $\alpha^{-1}\leq2L$. Since
$H=e^{\alpha(L-1)}F_\alpha$, equation \eqref{eq:scaled-bound} implies
\begin{equation*}
 H(x,t)\leq C\left[\frac{L(x,t)}t+\frac{L(x,t)^2}{R^2}+\frac{k(p,R_0)^\sigma}{R_0^2}L(x,t)^\sigma\right].
\end{equation*}
This proves \eqref{eq:main}. The parameter and the cylinder are chosen for a fixed target point after proving the uniform estimate, and they are held constant throughout each differentiation.
If $p\ge  n$, then $\sigma\leq2$. Since $L\ge 1$, $k(p,R_0)\leq1$ and $R\leq R_0/2$, the curvature term is absorbed into $CR^{-2}L^2$. Taking square roots proves \eqref{eq:main-quadratic}.

\begin{proof}[Proof of Corollary~\ref{cor:global-heat}]
Let $k_0=k(p,R_0)$ and let $\kappa=\kappa(n,p)$ be the threshold chosen in Theorem~\ref{thm:main}. Recall from the proof of Theorem~\ref{thm:main} that $\kappa\le \min\{1,\kappa_v(n,p)\}$. 
By Lemma~\ref{lem:2.1},
\begin{equation*}
k(p,S)\le c_0\left(\frac{S}{R_0}\right)^2 k_0 \qquad (S\ge R_0), \qquad c_0=(2\cdot 3^n)^{1/p}.
\end{equation*}
If $k_0>0$, set $S=R_0\max\left\{1,\sqrt{\frac{\kappa}{c_0 k_0}}\right\}.$
Then $S\ge R_0$, $k(p,S)\le \kappa$, and $S^{-2}\le (c_0/\kappa)K_{p,R_0}$. Indeed, if $S=R_0$, then $k_0\le \kappa\le c_0 k_0$, which gives both bounds directly. If $S>R_0$, Lemma~\ref{lem:2.1} yields $k(p,S)\le \kappa$ while $S^{-2}=(c_0/\kappa)K_{p,R_0}$ holds with equality.

Fix $x\in M$ and a time $t\in(0,T]$ with $U_t<\infty$. Let $v$ be any smooth positive heat solution on $M\times [t/2,t]$ satisfying $v\le D$ there, and set $\tilde{v}(y,\tau)=v(y,t/2+\tau)$ for $(y,\tau)\in M\times(0,t/2]$. For any scale $S>0$ with $k(p,S)\le \kappa$, apply the parameter estimate in Theorem~\ref{thm:main} to $\tilde{v}$ at $(x,t/2)$ with curvature scale $S$, ball radius $R=S/2$, and center $x$. Since
\begin{equation*}
\tilde{A}_{t/2}:=\max_{\overline{B}_{3S/4}(x)\times[t/4,t/2]} \tilde{v}
= \max_{\overline{B}_{3S/4}(x)\times[3t/4,t]} v \le D,
\end{equation*}
we have $(v(x,t)/D)^\alpha\le (\tilde{v}(x,t/2)/\tilde{A}_{t/2})^\alpha$ for every $0<\alpha\le 1/2$, and therefore
\begin{equation*}
\left(\frac{v(x,t)}{D}\right)^\alpha |\nabla\log v(x,t)|^2
\le C(n,p)\left[\frac{2}{\alpha t}+\frac{4}{\alpha^2 S^2}+\frac{k(p,S)^\sigma}{\alpha^\sigma S^2}\right].
\end{equation*}
For $k_0>0$, taking the scale $S$ chosen above and using $k(p,S)\le \kappa\le 1$, $S^{-2}\le (c_0/\kappa)K_{p,R_0}$, and $\alpha\le 1/2<1$ with $\gamma=\max\{2,\sigma\}$ yields
\begin{equation}\label{eq:3.44}
\left(\frac{v(x,t)}{D}\right)^\alpha |\nabla\log v(x,t)|^2
\le C(n,p)\left[\frac{1}{\alpha t}+\frac{K_{p,R_0}}{\alpha^\gamma}\right].
\end{equation}
If $k_0=0$, continuity of $\mathrm{Ric}_0^-\ge 0$ implies $\mathrm{Ric}\ge 0$ everywhere on $M$, so $k(p,S)=0\le \kappa$ for every $S>0$. Since Theorem~\ref{thm:main} requires no noncompactness or proper-ball assumption, the previous display holds for every $S>0$ with $k(p,S)=0$. Letting $S\to\infty$ proves \eqref{eq:3.44} in this case as well.

Set $l=l(x,t)$. For $l\ge 1$, apply \eqref{eq:3.44} with $v=u$, $D=U_t$, and $\alpha=\min\{1/2,1/l\}\in(0,1/2]$. Then $e^{\alpha l}\le e$ and $\alpha^{-1}\le 2l$, which gives
\begin{equation*}
|\nabla\log u(x,t)|^2 \le C(n,p)\left(\frac{l}{t}+K_{p,R_0}l^\gamma\right).
\end{equation*}
For $0\le l\le 1$, fix $\epsilon>0$ and apply \eqref{eq:3.44} with $v=U_t+\epsilon-u$, $D=U_t+\epsilon$, and $\alpha=1/2$. With $U_t$ fixed at time $t$, $v$ solves the heat equation and satisfies $\epsilon\le v<D$ on $M\times[t/2,t]$. Since $\nabla v=-\nabla u$, multiplying both sides by $D^{1/2}v^{3/2}/u^2$ and letting $\epsilon\downarrow 0$ yields
\begin{equation*}
|\nabla\log u(x,t)|^2
\le C(n,p)\left(t^{-1}+K_{p,R_0}\right)e^{2l}(1-e^{-l})^{3/2}
\le C(n,p)\left(t^{-1}+K_{p,R_0}\right)l,
\end{equation*}
where we used $e^{2l}\le e^2$ and $(1-e^{-l})^{3/2}\le l^{3/2}\le l$ for $l\in[0,1]$. 
Since $l\le l(1+l)^{\gamma-1}$ on $[0,1]$ and $l^\gamma\le l(1+l)^{\gamma-1}$ on $[1,\infty)$, combining the two ranges proves \eqref{eq:global-heat}. Finally, when $\mathrm{Ric}\ge 0$, taking $p=n$ and $R_0=1$ gives $K_{n,1}=0$, reducing \eqref{eq:global-heat} to $t|\nabla\log u(x,t)|^2\le C(n)\log(U_t/u(x,t))$.
\end{proof}

%\begin{remark}[A negative curvature background]
%The argument also applies to a negative curvature background.
%Fix $B>0$ and assume that $K\ge 0$, $\sqrt K R_0\leq B$, and $k_K(p,R_0)\leq\varepsilon(n,p,B)$, where $k_K$ is defined analogously to $k$ using $\Ric_K^-$.
%The relative volume comparison of Petersen--Wei \cite{PetersenWei:1997}, together with the Sobolev estimates of Dai--Wei--Zhang \cite{DWZ:2018}, gives \eqref{Sob} with $C_S=C_S(n,p,B)$ after a small-scale reduction and a covering argument.

%Repeating the weighted energy estimates and Moser iteration, with the additional background curvature term, yields
%\begin{equation*}
% |\nabla\log u|^2\leq C(n,p,B)\left[\frac Lt+\frac{L^2}{R^2}+KL+\frac{k_K(p,R_0)^\sigma}{R_0^2}L^\sigma\right].
%\end{equation*}
%The notation and the remaining assumptions are as in Theorem~\ref{thm:main}.
%The dependence on $\alpha$ in the weighted estimates is displayed explicitly, with all remaining constants uniform for $\alpha\in(0,1/2]$.
%Both the final constant and the smallness threshold may depend on $B$.
%We present the proof for $K=0$ to simplify the formulas and the dependence of the geometric constants.
%\end{remark}

\section*{Declarations}
\begin{itemize}
	\item Funding: The second author is partially supported by the Jiangsu Provincial Scientific Research Center of Applied Mathematics (No. BK20233002), and partially supported by the NNSFC (Nos. 12271093, 12301032).
	\item Conflict of interest/Competing interests: All authors disclose no relevant relationships.
	\item Ethics approval and consent to participate: Not applicable.
	\item Consent for publication: All authors agree to submit and publish this manuscript.
	\item Data availability: Not applicable.
	\item Materials availability: Not applicable.
	\item Code availability: Not applicable.
	%		\item Author contribution: These authors contributed equally to this work.
	\item Generative AI and AI-assisted Technologies: The authors declare that they did not use any AI to derive mathematical results in this article, except for the example in Remark 1.2.
\end{itemize}

\end{document}